\documentclass[11pt,a4paper]{article}
\usepackage[T1]{fontenc}
\usepackage[utf8]{inputenc}
\usepackage{lmodern}
\usepackage{amsmath,amssymb,amsthm,mathtools}
\usepackage[margin=27mm,headheight=14pt]{geometry}
\usepackage{microtype}
\usepackage{booktabs,array}
\usepackage{xcolor,fancyhdr}
\usepackage[unicode,colorlinks=true,linkcolor=blue!45!black,citecolor=blue!45!black,urlcolor=blue!45!black,filecolor=blue!45!black,bookmarksnumbered=true]{hyperref}
\hypersetup{pdfcreator={LaTeX},pdfsubject={The lonely runner conjecture}}
\numberwithin{equation}{section}
\theoremstyle{plain}
\newtheorem{theorem}{Theorem}[section]
\newtheorem{lemma}[theorem]{Lemma}
\newtheorem{proposition}[theorem]{Proposition}

\theoremstyle{definition}

\theoremstyle{remark}
\newtheorem{remark}[theorem]{Remark}

\newcommand{\ZZ}{\mathbb Z}

\newcommand{\RR}{\mathbb R}
\newcommand{\TT}{\mathbb T}
\newcommand{\Zhat}{\widehat{\ZZ}}
\newcommand{\Zhatx}{\widehat{\ZZ}^{\times}}
\newcommand{\floor}[1]{\left\lfloor #1\right\rfloor}

\newcommand{\set}[1]{\left\{#1\right\}}
\newcommand{\abs}[1]{\left|#1\right|}
\newcommand{\norm}[1]{\left\|#1\right\|}
\newcommand{\dist}{\operatorname{dist}}
\newcommand{\e}{\mathrm{e}}
\newcommand{\one}{\mathbf 1}
\title{The lonely runner conjecture for speeds slightly above\\twice the number of runners}
\author{Bogdan Dumitru \and Mihai Nacu}
\hypersetup{pdfauthor={Bogdan Dumitru; Mihai Nacu}}
\newcommand{\authoraddress}[2]{%
  \par\noindent #1\\
  Faculty of Mathematics and Computer Science, University of Bucharest, Romania\\
  \textit{Email address:} \href{mailto:#2}{\nolinkurl{#2}}\par\medskip}
\newcommand{\authoraddresses}{%
  \par\bigskip{\small
  \authoraddress{Bogdan Dumitru}{bogdan.dumitru@fmi.unibuc.ro}
  \authoraddress{Mihai Nacu}{mihainacu906@gmail.com}}}
\date{}
\hypersetup{pdftitle={The lonely runner conjecture for speeds slightly above twice the number of runners}}
\begin{document}
\maketitle
\begin{abstract}
The lonely runner conjecture asserts that for every set $V$ of $k$ distinct
positive integers there is a real number $t$ with $\norm{vt}\ge 1/(k+1)$ for
all $v\in V$, where $\norm{x}$ denotes the distance from $x$ to the nearest
integer. Tao proved the conjecture when every speed is at most $1.2k$. Bohman
and Peng reached $2k-\exp(C(\log\log k)^2)$ for large $k$, and Pomerance
improved the deficit to $c(\log k)^2$. We prove that there are absolute
constants $\epsilon>0$ and $k_0$ such that whenever $k\ge k_0$ and every
speed is at most $(2+\epsilon)k$, a rational time satisfies the conjecture.
The proof classifies the configurations near height $2k$ for which strict
inequality becomes rare. If all but $o(k)$ speeds are at most $2k+2$ and the
measure of times in $[0,1]$ with $\min_{v\in V}\norm{vt}>1/(k+1)$ tends
to zero, then $o(k)$ replacements suffice to obtain either
$\{1,\dots,k\}$ or $\{2,4,\dots,2k\}$. We prove this stability statement
by counting residues on grids on both sides of $2(k+1)$. For all sufficiently
large $k$, replacing at most $\alpha(k+1)$ speeds in either configuration
preserves a lonely time if the resulting speeds are at most $7(k+1)/3$,
where $\alpha>0$ is computable. The compactness argument gives no numerical
values for $\epsilon$ or $k_0$. The main theorem and both intermediate
statements have been formally verified in the Lean proof assistant.
\end{abstract}

\section{Introduction}\label{sec:intro}

For a real number $x$ let $\norm{x}$ be its distance to the nearest integer.
The lonely runner conjecture of Wills~\cite{Wills1967} and
Cusick~\cite{Cusick1973} states that for every set $V$ of $k$ distinct
positive integers there is a real number $t$ such that
\begin{equation}\label{eq:lrc}
  \norm{vt}\ge \frac{1}{k+1}\qquad\text{for all } v\in V.
\end{equation}
In the language of Bienia, Goddyn, Gvozdjak, Seb\H{o} and
Tarsi~\cite{BGGST1998}, $k+1$ runners with distinct constant speeds run on a
circle of length one, and each runner is at some time at distance at least
$1/(k+1)$ from all the others. The bound $1/(k+1)$ cannot be improved, as the
speeds $1,2,\dots,k$ show. The cases through fifteen runners, including the
stationary observer, are known
\cite{BarajasSerra2008,Rosenfeld2025,Trakulthongchai2025,SungkawichaiTrakulthongchai2026,Allikvere2026}.
Tao~\cite{Tao2018} and Malikiosis, Santos and Schymura~\cite{MSS2025} reduced
the verification for a fixed number of runners to a finite computation. A
survey of the problem is given by Perarnau and Serra~\cite{PerarnauSerra}.

\paragraph{Speeds of bounded size.}
A second line of work proves the conjecture for all large $k$ under an upper
bound on the speeds in terms of $k$. If $\max V\le k$, then
$V=\{1,\dots,k\}$ and $t=1/(k+1)$ satisfies \eqref{eq:lrc}. Tao~\cite{Tao2018}
proved the conjecture when $\max V\le 1.2k$. Bohman and
Peng~\cite[Theorem~1.3]{BohmanPeng2022} proved that for large $k$ every set
with $k<\max V\le 2k-\exp(C(\log\log k)^2)$ has a time at which all the
inequalities in \eqref{eq:lrc} are strict. They used coprime mappings
between intervals. Pomerance~\cite{Pomerance2022} improved the upper bound for
the conjecture to
$\max V\le 2k-c'(\log k)^2$ by a sharper coprime matching theorem.
Pomerance also wrote that ``it remains a challenge to show it when
$\{v_1,\dots,v_n\}\subset[2n]$, much less the full
conjecture''~\cite[p.~2]{Pomerance2022}, with $n$ there denoting the number of
moving runners. The present paper settles this case for all large $k$, and
extends it by a fixed proportion.

Call a time $t$ \emph{strictly lonely} if strict inequality holds in
\eqref{eq:lrc} for every $v\in V$. There are sets with no strictly lonely
time arbitrarily close to height $2k$ in relative terms. For $h\ge2$ an
integer, put $r=\prod_{p<2h}p$ and $k=r+h-1$, and replace $r$ in
$\{1,\dots,k\}$ by $2r$. Every integer in $[h,2h)$ has a prime factor
dividing $r$, so the single-acceleration criterion of Goddyn and
Wong~\cite[Theorem~2.3]{GoddynWong2006} gives equality in the lonely
runner bound. Here $2k-\max V=2h-2=(1+o(1))\log k$ by the prime
number theorem.
Zhang~\cite{Zhang2026}
classified the sets differing from $\{1,\dots,k\}$ in one element whose
best clearance is exactly $1/(k+1)$, and showed that their largest speed
can be of order $k\log k$. The examples above explain why the conclusion
near $2k$ must allow equality and why a stability theorem must allow
replacements.

\paragraph{Results.}
Throughout the paper we write $n=k+1$ for the number of runners including a
stationary observer, so that $V$ has $n-1$ elements and the threshold in
\eqref{eq:lrc} is $1/n$. A real $t$ satisfying \eqref{eq:lrc} is called a
\emph{lonely time} for $V$. Let
\[
  D_n(V)=\abs{\set{t\in\RR/\ZZ:\ \norm{vt}>1/n\ \text{for all } v\in V}}
\]
be the Lebesgue measure of the set of strictly lonely times. For $g\in\{1,2\}$
let $P_g(n)=\{g,2g,\dots,(n-1)g\}$, and for two sets $V,V'$ with $n-1$
elements write $\dist(V,V')=\abs{V\setminus V'}$ for the number of
replacements that turn $V$ into $V'$.

\begin{theorem}\label{thm:main}
There are absolute constants $\epsilon>0$ and $n_0$ with the following
property. If $n\ge n_0$ and $V$ is a set of $n-1$ distinct positive integers
with $\max V\le(2+\epsilon)n$, then $V$ has a lonely time. The lonely time can
be chosen rational.
\end{theorem}

Since $(2+\epsilon)k<(2+\epsilon)n$, the statement in the abstract follows
with $k_0=n_0$. Theorem~\ref{thm:main} follows by a compactness argument from the
following two results.

\begin{theorem}[Stability at height two]\label{thm:stability}
Let $n_j\to\infty$ and let $V_j$ be sets of $n_j-1$ distinct positive integers
such that $\abs{V_j\setminus[1,2n_j]}=o(n_j)$ and $D_{n_j}(V_j)\to 0$. Then
\[
  \min_{g\in\{1,2\}}\dist\bigl(V_j,P_g(n_j)\bigr)=o(n_j).
\]
\end{theorem}

\begin{theorem}[Replacement near the two templates]\label{thm:replacement}
There are absolute constants $\alpha>0$ and $N$ with the following property.
Let $n\ge N$, $g\in\{1,2\}$, and let $V$ be a set of $n-1$ distinct positive
integers with $\max V\le 7n/3$ and $\dist(V,P_g(n))\le\alpha n$. Then $V$ has
a lonely time.
\end{theorem}

To see how the two theorems give a fixed improvement above $2n$, suppose
there were counterexamples of height at most $(2+o(1))n$ for arbitrarily
large $n$. Distinctness leaves room for only $o(n)$ speeds above $2n$, so
Theorem~\ref{thm:stability} puts each set within $o(n)$ replacements of one
of the two templates. Its height is eventually below $7n/3$, where
Theorem~\ref{thm:replacement} supplies a lonely time. The replacement
constants are computable. Compactness in Theorem~\ref{thm:stability}
gives no rate for the improvement in Theorem~\ref{thm:main}.

\paragraph{Method.}
For stability we may first replace the $o(n)$ exceptional speeds so that
$V\subset[1,2n]$, because the times excluded by each speed have measure $2/n$.
Call $q$ \emph{free} if it divides no speed. Just above $2n$ every
denominator is free. Doubling the residues modulo odd $q$ in this range
and sieving the progressions $q,q-h,q-2h$ give free denominators just
below $2n$. In each band considered there, we restrict to denominators
with no prime factor up to a cutoff chosen sufficiently large for that
band. A positive fraction of these denominators are free, with the same
lower bound as the bands approach $2n$ (Proposition~\ref{prop:free}).

For such a free $q<2n$, let $N_q(h)$ count the signed speeds $\pm v$
congruent to $h$ modulo $q$. If $(h,q)=1$ and $N_q(h)=0$, then at
$a/q$ with $ah\equiv1\pmod q$ all speeds avoid the residues $0,\pm1$,
giving clearance at least $2/q>1/n$. In each fixed band, a positive
proportion of these grid points would give strict times of positive
total measure (Lemma~\ref{lem:centres}). Thus vanishing strict measure
leaves few empty residues after the sieve. As $\sum_hN_q(h)=2(n-1)$ is
close to $q$, most residues in the resulting average have count one.
Away from the ends of $[0,q]$, only $h$ and $q-h$ can contribute to
this count, so exactly one of these two speeds is usually present
(Lemma~\ref{lem:reflectioncount}).

To use the approximate identity we pass to a limit. The normalized counting
measures of $(v/n,v)$, $v\in V$, converge along a subsequence to a measure
$F\,dx\,dr$ on $[0,2]\times\Zhat$, where $\Zhat$ is the profinite completion of
the integers. The free denominators converge to a measure concentrated on
$\{2\}\times\Zhatx$. A Fourier argument shows that $F$ takes only the
values zero and one and satisfies $F(x,r)+F(2-x,b-r)=1$ almost everywhere
for every $b$ in the support of this limiting measure. The support has
positive measure among the units, which forces $F$ to depend on $r$
through a finite modulus. To order the speeds within each residue class,
we also use the inequality obtained from free denominators that approach
$2n$ from below. Comparing that inequality with reflection at $2$ shows
that each class is occupied on an initial interval
(Lemma~\ref{lem:monotone}). Perturbing rational times then determines the
lengths of these intervals and leaves just $P_1(n)$ and $P_2(n)$
(Proposition~\ref{prop:classification}).

The proof of Theorem~\ref{thm:replacement} (Section~\ref{sec:replacement}) works directly at
finite $n$. It pairs missing elements of the template with their multiples
among the added speeds and tests grids of size $q=2x+d$ for a missing element
$d$ and many integers $x$ slightly above $n$. The proof of Theorem~\ref{thm:main} is
completed in Section~\ref{sec:main}. Section~\ref{sec:remarks} discusses effectivity,
the formal verification of the proof in Lean, and the case of larger speeds.

\section{Preliminaries}\label{sec:prelim}

Write $\TT=\RR/\ZZ$ with Lebesgue measure. For a finite set $V$ of positive
integers put $S_n(V)=\{t\in\TT:\norm{vt}>1/n \text{ for all } v\in V\}$ and
$D_n(V)=\abs{S_n(V)}$. This definition applies to sets of any size.

\begin{lemma}\label{lem:rows}
For every positive integer $v$ the set $\{t\in\TT:\norm{vt}\le1/n\}$ has
measure $2/n$. Consequently, if $V'$ is obtained from $V$ by adding $s$
elements and removing any number of elements, then
$D_n(V')\ge D_n(V)-2s/n$.
\end{lemma}

\begin{proof}
The map $t\mapsto vt$ preserves Lebesgue measure on $\TT$, and
$\{y:\norm{y}\le1/n\}$ has measure $2/n$. Removing an element can only enlarge
$S_n$, and adding one removes from $S_n$ a set of measure at most $2/n$.
\end{proof}

\subsection{Elementary arithmetic}

Let $f(d)=d/\varphi(d)$, where $\varphi$ is Euler's function.

\begin{lemma}\label{lem:moment}
There is an absolute constant $C_1$ such that $\sum_{d\le X}f(d)^2\le C_1X$
for every $X\ge1$. In particular, if $d_1,\dots,d_m\le X$ are distinct and
$f(d_i)\ge L>0$ for all $i$, then $mL^2\le C_1X$.
\end{lemma}

\begin{proof}
For every $d$ we have $f(d)^2=\prod_{p\mid d}(1-1/p)^{-2}=\sum_{e\mid d}c(e)$,
where the sum runs over squarefree $e$ and $c$ is the multiplicative function
with $c(p)=(1-1/p)^{-2}-1=(2p-1)/(p-1)^2$. Hence
\[
  \sum_{d\le X}f(d)^2=\sum_{e}c(e)\floor{X/e}\le X\prod_p\Bigl(1+\frac{c(p)}{p}\Bigr),
\]
and the product converges because $c(p)/p\le 2/(p-1)^2$.
\end{proof}

\begin{lemma}\label{lem:numerators}
Let $0<a<b$ and $\beta>0$ be fixed. If $Q$ is a set of integers in $[an,bn]$
with $\abs{Q}\ge\beta n$, then $\sum_{q\in Q}\varphi(q)\ge c\,n^2$ for all
large $n$, with $c>0$ depending only on $a$, $b$ and $\beta$.
\end{lemma}

\begin{proof}
Choose $T$ with $C_1bn/T^2\le\beta n/2$. By Lemma~\ref{lem:moment} at most
$\beta n/2$ elements of $Q$ satisfy $f(q)>T$. Each of the remaining elements
has $\varphi(q)=q/f(q)\ge an/T$.
\end{proof}

\subsection{From many good grid points to positive measure}

The following lemma is the only way in which the hypothesis $D_n(V)\to0$
enters the proof of Theorem~\ref{thm:stability}.

\begin{lemma}\label{lem:centres}
Fix $C\ge1$, $0<a<b$, $B\ge0$, $\gamma>0$ and $c>0$. Let $V\subset[1,Cn]$ be a
set of integers. Suppose there are at least $cn^2$ distinct reduced fractions
$\ell/q\in\TT$ with $an\le q\le bn$, each with a real number $y$ such that
$\abs{y}\le B/n^2$ and
\[
  \norm{v(\ell/q+y)}\ge(1+\gamma)/n\qquad\text{for all } v\in V.
\]
Then $D_n(V)\ge c'$, where $c'>0$ depends only on $C,a,b,B,\gamma,c$.
\end{lemma}

\begin{proof}
If $\abs{z}<\gamma/(Cn^2)$, then $\norm{v(\ell/q+y+z)}>1/n$ for all $v\in V$,
since $v\le Cn$. Hence $S_n(V)$ contains the intervals $I_{\ell/q}$ of radius
$\gamma/(2Cn^2)$ around the points $\ell/q+y$. Two distinct reduced fractions
with denominators at most $bn$ are at distance at least $1/(b^2n^2)$ on
$\TT$. A point of $\TT$ that lies in $I_{\ell/q}$ is within distance
$(B+\gamma/(2C))/n^2$ of $\ell/q$, so it lies in at most
$1+2b^2(B+\gamma/(2C))$ of these intervals. Therefore
\[
  D_n(V)\ge \frac{cn^2\cdot\gamma/(Cn^2)}{1+2b^2(B+\gamma/(2C))}.\qedhere
\]
\end{proof}

We shall apply Lemma~\ref{lem:centres} at a reduced point $\ell/q$ shifted by
$y=u/(nq)$ with a fixed real $u$. The position of $vt$ modulo one, measured in
units of $1/q$, is then $\ell v+uv/n$ modulo $q$. We call the representative
of $\ell v$ in $(-q/2,q/2]$ the \emph{residue} of $v$ at $\ell/q$. If this
residue has absolute value $\kappa$ and $v\le Cn$, the shifted position is at
distance at least $\kappa-C\abs{u}$ from $q\ZZ$. The threshold $1/n$
corresponds to $q/n$ units of $1/q$.

\subsection{Rough integers}

For a fixed $P\ge3$ let $W=W_P=\prod_{p\le P}p$ and
$\rho=\rho_P=\prod_{p\le P}(1-1/p)$. An integer is \emph{rough} if it is
coprime to $W$. Rough integers are odd.

\begin{lemma}\label{lem:rough}
Let $I\subset(0,\infty)$ be a fixed bounded interval.
\begin{enumerate}
\item The number of rough integers in $nI$ is $\rho\abs{I}n+O(W)$.
\item If $I\subset[1,3]$, the number of pairs $(q,h)$ with $q\in nI$ rough,
  $0\le h<q$ and $\gcd(h,q)>1$ is at most $(3/P)\rho\abs{I}n^2+O_{I,P}(n\log n)$.
\item $\rho_P\ge c_2P^{-1/3}$ for an absolute constant $c_2>0$.
\end{enumerate}
\end{lemma}

\begin{proof}
Part (1) follows by counting complete periods modulo $W$. For part (2), a
common factor of $h$ and a rough $q$ is divisible by a prime $p>P$. For such a
$p$, the rough $q\in nI$ divisible by $p$ are $q=pj$ with $j$ rough and
$j\in nI/p$, and there are at most $\rho\abs{I}n/p+O(W)$ of them. For each such
$q$ there are at most $q/p+1\le3n/p+1$ multiples $h$ of $p$ in $[0,q)$.
Summing over $p>P$ gives at most
$3\rho\abs{I}n^2\sum_{p>P}p^{-2}+O_{I,P}(n\log n)$, and
$\sum_{p>P}p^{-2}\le\sum_{j>P}j^{-2}\le1/P$. For part (3), we have
$\log\rho_P=-\sum_{p\le P}1/p+O(1)$. Primes $p\ge5$ are congruent to $\pm1$
modulo $6$, and the reciprocals of the integers in these two classes up to
$P$ sum to at most $\frac13\log P+O(1)$.
\end{proof}

\section{Free denominators just below twice the population}\label{sec:free}

In Sections~\ref{sec:free}--\ref{sec:classification} we
fix an infinite set $\mathcal N$ of integers and, for each $n\in\mathcal N$, a
set $V=V_n\subset[1,2n]$ of $n-1$ integers with $D_n(V_n)\to0$ as
$n\to\infty$ in $\mathcal N$. All limits are taken along $\mathcal N$ or along
subsequences of it chosen below. Let $A=A_n$ be the indicator function of $V$
on $\ZZ$. Recall that $q$ is free if it divides no element of $V$.
For every positive integer $q$ and residue $h\bmod q$ put
\[
  N_q(h)=\#\{v\in V: v\equiv h \pmod q\}+\#\{v\in V: -v\equiv h\pmod q\}.
\]
Each speed contributes once with each sign, so
$\sum_{h\bmod q}N_q(h)=2(n-1)$.

\begin{proposition}\label{prop:free}
There are absolute constants $\eta>0$ and $\tau_0>0$ with the following
property. For every $0<\tau<\tau_0$ let $K_\tau=(2-3\tau,2-\tau/16)$. Then for
every sufficiently large $P$, depending on $\tau$,
\[
  \liminf_{n\in\mathcal N}\
  \frac{\#\{q\in nK_\tau:\ q \text{ rough and free}\}}{\rho_P\abs{K_\tau}n}\ \ge\ \eta.
\]
\end{proposition}

The proof occupies the rest of this section. It first shows that a certain
pattern of residues modulo denominators just above $2n$ is rare, and then that
this pattern is forced whenever many rough integers just below $2n$ belong to
$V$. Since an integer $t$ with $n<t<2n$ is free exactly when $t\notin V$, this
proves the proposition.

\paragraph{Step 1: a rare pattern above $2n$.}
Let $0<\delta<\delta_0$ with an absolute $\delta_0$ chosen below, and let
$Q^+$ be the set of rough $q\in((2+\delta)n,(2+2\delta)n)$. Since $q>2n$, every
such $q$ is free and odd, and for $0\le h<q$ we have
$N_q(h)=A(h)+A(q-h)$.

\begin{lemma}\label{lem:rare}
The number of pairs $(q,h)$ with $q\in Q^+$, $h\in\ZZ/q\ZZ$, $N_q(h)\ge1$ and
$N_q(2h)=2$ is at most
$\bigl(C_3(\sqrt\delta+1/P)+o(1)\bigr)\rho\delta n^2$, with an absolute
constant $C_3$.
\end{lemma}

\begin{proof}
Fix $q\in Q^+$. Let $n_j$ be the number of residues $h$ with $N_q(h)=j$. Then
$n_0+n_1+n_2=q$ and $n_1+2n_2=2(n-1)$, so $n_2\le n_0$. Doubling is a
permutation of $\ZZ/q\ZZ$ because $q$ is odd. Hence the number of $h$ with
$N_q(2h)=2$ equals $n_2$, and
\begin{align*}
\#\{h: N_q(h)\ge1,\ N_q(2h)=2\}
 &= n_2-\#\{h: N_q(h)=0,\ N_q(2h)=2\}\\
 &\le n_0-\#\{h: N_q(h)=0,\ N_q(2h)=2\}\\
 &=\#\{h: N_q(h)=0,\ N_q(2h)\le1\}.
\end{align*}
It therefore suffices to bound the number of pairs with $N_q(h)=0$ and
$N_q(2h)\le1$. Pairs with $\gcd(h,q)>1$ number at most
$(3/P)\rho\delta n^2+o(n^2)$ by Lemma~\ref{lem:rough}. Let
$m(h)=\min(2h\bmod q,\ (-2h)\bmod q)$. Since doubling is a permutation, at most
$2\sqrt\delta n+2$ residues per $q$ have $m(h)<\sqrt\delta n$, which gives at
most $C\sqrt\delta\rho\delta n^2+O(n)$ pairs.

For each remaining pair let $\ell\equiv h^{-1}\pmod q$. A speed has residue
$\pm1$ at $\ell/q$ exactly when it is congruent to $\pm h$, so no speed has
residue $\pm1$, and no speed has residue $0$ since $q>2n$. The speeds with
residue $\pm2$ are those congruent to $\pm2h$, namely the elements of $V$ among
$2h\bmod q$ and $q-(2h\bmod q)$. At most one of them is present, and if it is
present it is at least $m(h)\ge\sqrt\delta n$. Shift by $u/(nq)$ with
$\abs{u}=4\sqrt\delta$, choosing the sign so that this speed moves away from
$0$. Its distance from $q\ZZ$ becomes at least $2+4\delta$, and at most
$2+8\sqrt\delta<q/2$. Every other speed has residue of absolute value at least
$3$ and moves by at most $8\sqrt\delta$. The threshold is $q/n<2+2\delta$. For
$\delta_0$ small enough, $\min(2+4\delta,3-8\sqrt\delta)\ge(2+2\delta)+2\delta$,
so every speed satisfies $\norm{vt}\ge(1+\gamma)/n$ with
$\gamma=\delta/2$. Distinct pairs $(q,h)$ give distinct reduced fractions
$\ell/q$. Since $D_n(V)\to0$, Lemma~\ref{lem:centres} shows that these pairs number
$o(n^2)$ for each fixed $\delta$ and $P$.
\end{proof}

\paragraph{Step 2: occupied low doubles.}

\begin{lemma}\label{lem:lowdoubles}
Let $0<\tau\le1/5$. For all large $n\in\mathcal N$ there are at least
$\tau n/100$ integers $h$ with $6\mid h$, $\tau n/8\le h\le\tau n/2$ and
$2h\in V$.
\end{lemma}

\begin{proof}
Let $Q_0$ be the set of multiples of $12$ in $[\tau n/4,\tau n/2]$, so
$\abs{Q_0}=\tau n/48+O(1)$. Suppose $q_0\in Q_0$ and $q_0,2q_0\notin V$. At a
reduced point $\ell/q_0$ shifted by $u/(nq_0)$ with $u=2/5$, a speed $v=jq_0$
has $j\ge3$ and $j\le 2n/q_0\le8/\tau$, and $\norm{vt}=2j/(5n)\ge 6/(5n)$ for
large $n$. Every other speed has residue at least $1$ in absolute value and
moves by at most $4/5$ units of $1/q_0$, so
$\norm{vt}\ge1/(5q_0)\ge2/(5\tau n)\ge2/n$. If at least $\beta n$ elements of
$Q_0$ had this property for a fixed $\beta>0$ and infinitely many $n$,
Lemmas~\ref{lem:numerators} and~\ref{lem:centres} would give $D_n(V)$ bounded below. Hence all
but $o(n)$ elements $q_0\in Q_0$ satisfy $q_0\in V$ or $2q_0\in V$. In the
first case put $h=q_0/2$, and in the second put $h=q_0$. Each such $h$ arises
from at most two elements of $Q_0$.
\end{proof}

\paragraph{Step 3: a sieve over three-term progressions.}

\begin{proof}[Proof of Proposition~\ref{prop:free}]
Let $\tau<\tau_0\le1/5$, $K=K_\tau$, and let $H$ be the set given by
Lemma~\ref{lem:lowdoubles}. Let $\delta\le\tau/32$. For $h\in H$ and
$q\in((2+\delta)n,(2+2\delta)n)$ the integers $t=q-h$ and $t'=q-2h$ lie in
$nK$. Let $\mathcal T$ be the set of pairs $(q,h)$ with $h\in H$ such that $q$,
$q-h$ and $q-2h$ are all rough. At the primes $2$ and $3$ exactly one residue
class of $q$ is excluded because $6\mid h$. At a prime $5\le p\le P$ at most
three classes are excluded. By the Chinese remainder theorem,
\[
  \abs{\mathcal T}\ \ge\ \abs{H}\Bigl(\frac{\delta n}{3}\prod_{5\le p\le P}\Bigl(1-\frac3p\Bigr)-O(W)\Bigr)
  \ \ge\ c\,\tau\rho^3\delta n^2-O(Wn),
\]
since $\prod_{p\ge5}(1-3/p)(1-1/p)^{-3}$ converges to a positive limit.

If $(q,h)\in\mathcal T$ and both $q-h$ and $q-2h$ belong to $V$, then
$N_q(h)\ge1$ and $N_q(2h)=A(2h)+A(q-2h)=2$, because $2h\in V$ and $2h<q$. So
such pairs are counted in Lemma~\ref{lem:rare}. Every other pair in $\mathcal T$
has a missing rough integer $z\in nK$ in the role $z=q-h$ or $z=q-2h$. For a
fixed rough $z$, the pairs with $q-h=z$ require $q$ and $2z-q$ to be rough.
At each odd prime $p\le P$ this excludes two distinct classes of $q$, since
$p\nmid z$. Ignoring the prime $2$, the number of such $q$ is at most
$4\rho^2\delta n+O(W)$, because $1-2/p\le(1-1/p)^2$. The pairs with $q-2h=z$
require $q$ and $(q+z)/2$ to be rough, and the same bound holds. Let $M$ be
the number of rough integers in $nK$ that are not in $V$. Combining with
Lemma~\ref{lem:rare},
\[
  c\,\tau\rho^3\delta n^2-8M\rho^2\delta n-O(MW+Wn)\ \le\
  \bigl(C_3(\sqrt\delta+1/P)+o(1)\bigr)\rho\delta n^2.
\]
Write $M=\mu\rho\abs{K}n$ and use $\abs{K}<3\tau$. Dividing by
$\rho\delta n^2$ gives
\[
  c\,\tau\rho^2\ \le\ 24\,\tau\rho^2\mu+C_3(\sqrt\delta+1/P)+o(1).
\]
By Lemma~\ref{lem:rough}(3) we have $P\rho_P^2\to\infty$, so for $P$ large in terms
of $\tau$ we have $C_3/P\le c\tau\rho^2/4$. With $P$ fixed, choose $\delta$
so small that $C_3\sqrt\delta\le c\tau\rho^2/4$. Then
$\liminf\mu\ge c/48$. Every integer $t\in nK$ satisfies $2t>2n$, so it is free
exactly when $t\notin V$. This proves the proposition with $\eta=c/48$.
\end{proof}

\section{Limit objects}\label{sec:limits}

Let $\Zhat$ be the profinite completion of $\ZZ$, the inverse limit of the
groups $\ZZ/m\ZZ$. It is a compact metrizable abelian group. Let $dr$ be its
Haar probability measure, which gives every residue class $c+m\Zhat$ measure
$1/m$, and let $du$ be the Haar probability measure of the group of units
$\Zhatx$, which gives every unit class modulo $m$ measure $1/\varphi(m)$.
Integers are identified with their images in $\Zhat$. The residue classes
$c+m\Zhat$ are open and closed. On $\RR\times\Zhat$ we use the product of
Lebesgue measure $dx$ and $dr$. A \emph{step function} is a finite linear
combination of indicator functions of sets $J\times(c+m\Zhat)$ with $J$ a
bounded interval. Step functions are dense in $L^1(dx\,dr)$, and translation
is continuous in $L^1(dx\,dr)$.

\paragraph{The speed profile.}
Let $\mu_n=n^{-1}\sum_{v\in V}\delta_{(v/n,v)}$ and
$\lambda_n=n^{-1}\sum_{1\le v\le2n}\delta_{(v/n,v)}$, measures on the compact
space $[0,2]\times\Zhat$. Counting integers in residue classes shows that
$\lambda_n$ converges weakly to $dx\,dr$ on $[0,2]\times\Zhat$. Since
$\mu_n\le\lambda_n$, every weak limit $\mu$ of a subsequence of $(\mu_n)$
satisfies $\mu\le dx\,dr$, so $\mu=F\,dx\,dr$ with $0\le F\le1$, and
$\int F=1$ because $\abs{V}=n-1$. We extend $F$ by $0$ outside
$[0,2]\times\Zhat$ and put $F^0=\one_{[0,2]}-F$. Since $\mu\le dx\,dr$, the
boundaries of the sets $J\times(c+m\Zhat)$ have $\mu$-measure zero, so
\begin{equation}\label{eq:cylinder}
  \frac1n\#\{v\in V:\ v/n\in J,\ v\equiv c\pmod m\}\ \to\ \int_{J\times(c+m\Zhat)}F\,dx\,dr .
\end{equation}

\paragraph{The free denominators.}
Fix a sequence $\tau_i\downarrow0$ with $\tau_i<\tau_0$, put $K_i=K_{\tau_i}$
and $d_i=3\tau_i$. For each $i$ and each $P\ge P_0(\tau_i)$, the threshold of
Proposition~\ref{prop:free}, let $Q=Q_{i,P}(n)$ be the set of rough free $q\in nK_i$ and
\[
  \nu^n_{i,P}=\frac{1}{\rho_P\abs{K_i}n}\sum_{q\in Q}\delta_{(q/n,q)} .
\]
These measures have bounded mass by Lemma~\ref{lem:rough}(1). By a diagonal
argument we choose one subsequence of $\mathcal N$ along which $\mu_n\to\mu$
and $\nu^n_{i,P}\to\nu_{i,P}$ weakly for all $i$ and $P$. By
Proposition~\ref{prop:free}, each $\nu_{i,P}$ has mass in $[\eta,1]$. If every prime
factor of $m$ is at most $P$, then every rough integer is a unit modulo $m$,
and the rough integers in $nK_i$ are equidistributed among the unit classes
modulo $m$, each class receiving $\rho_P\abs{K_i}n/\varphi(m)+O_{P,m}(1)$ of
them. Hence the image $\bar\nu_{i,P}$ of $\nu_{i,P}$ on $\Zhat$ satisfies
$\bar\nu_{i,P}(c+m\Zhat)\le du(c+m\Zhat)$ for every unit class $c$, and
$\bar\nu_{i,P}(c+m\Zhat)=0$ for every class $c$ that is not a unit.

Next choose a subsequence of $P\to\infty$ along which $\nu_{i,P}\to\nu_i$ for
every $i$. Then $\nu_i$ has mass in $[\eta,1]$, is supported in
$\overline{K_i}\times\Zhatx$, and its image $\bar\nu_i$ on $\Zhat$ satisfies
$\bar\nu_i\le du$. Finally choose a subsequence of $i$ along which $\nu_i$
converges weakly. Since the supports shrink to $\{2\}\times\Zhatx$, the limit
has the form $\delta_2\otimes\nu$ with $\nu\le du$ and $\nu(\Zhatx)\ge\eta$.
The order of the limits is always: first $n$, then $P$, then $i$.

\paragraph{The reflection count.}
For $q\in Q_{i,P}(n)$ we have $q>(2-3\tau_i)n>n$ and $N_q(0)=0$ because
$q$ is free. We count the empty nonzero residues and use the total
$\sum_hN_q(h)=2(n-1)$ to bound the number of repeated residues as well.

\begin{lemma}\label{lem:reflectioncount}
For fixed $i$ and $P\ge P_0(\tau_i)$,
\begin{align}
  \sum_{q\in Q}\#\{h\bmod q: N_q(h)=0\} &\le \bigl(C_4/P+o(1)\bigr)\rho\abs{K_i}n^2, \label{eq:empty}\\
  \sum_{q\in Q}\sum_{h\bmod q}\abs{N_q(h)-1} &\le \bigl(C_4(d_i+1/P)+o(1)\bigr)\rho\abs{K_i}n^2, \label{eq:L1}
\end{align}
with an absolute constant $C_4$. Moreover, if $d_in<h<q-d_in$, then
$N_q(h)=A(h)+A(q-h)$.
\end{lemma}

\begin{proof}
If $\gcd(h,q)=1$ and $N_q(h)=0$, then at $\ell/q$ with $\ell h\equiv1$ no
speed has residue $0$ or $\pm1$. Every speed therefore satisfies
$\norm{v\ell/q}\ge2/q\ge 2/((2-\tau_i/16)n)$, which exceeds $1/n$ by a fixed
factor. By Lemma~\ref{lem:centres} there are $o(n^2)$ such pairs. Pairs with
$\gcd(h,q)>1$ are bounded by Lemma~\ref{lem:rough}(2). This proves
\eqref{eq:empty}. Next,
$\sum_h\abs{N_q(h)-1}=\sum_h(N_q(h)-1)+2\#\{N_q=0\}=2(n-1)-q+2\#\{N_q=0\}$,
and $2(n-1)-q<3\tau_in=d_in$. Summing over $q$ and using
$\abs{Q}\le(1+o(1))\rho\abs{K_i}n$ gives \eqref{eq:L1}. For the last claim,
the positive representatives of $h$ and $-h$ begin with $h$ and $q-h$,
respectively. Their next representatives are $q+h$ and $2q-h$. In the stated
interior range, both $h$ and $q-h$ exceed $d_i n$. Since $q>(2-d_i)n$,
both next representatives exceed $2n$. Hence $N_q(h)=A(h)+A(q-h)$.
\end{proof}

\section{Passing the reflection identity to the limit}\label{sec:fourier}

The approximate identity $A(h)+A(q-h)\approx1$ involves products of the
moving indicator function $A$, and weak limits do not commute with
products. We control the products through exponential sums. Write
$\e(x)=\exp(2\pi ix)$. A sequence $(\theta_n)$ in $\TT$, indexed by the
current subsequence, is \emph{divergent} if $n\norm{k\theta_n}\to\infty$ for
every fixed integer $k\ge1$.

\begin{lemma}\label{lem:divergent}
If $(\theta_n)$ is divergent, then $n^{-1}\sum_{v\in V}\e(\theta_nv)\to0$, and
the same holds for the sum restricted to $v/n$ in any fixed interval.
\end{lemma}

\begin{proof}
First let $I$ be a closed interval contained in $(0,2)$, and put
$S_n=n^{-1}\sum_{v/n\in I}A(v)\e(-\theta_nv)$ and
$S'_n=n^{-1}\sum_{v/n\in 2-I}A(v)\e(\theta_nv)$. Pass to a further subsequence
along which $S_n\to B$ and $S'_n\to C_0$. Let $i$ be so large that
$I\subset(d_i,2-2d_i)$. For $q\in Q=Q_{i,P}(n)$ and $h/n\in I$ we then have
$d_in<h<q-d_in$, so by Lemma~\ref{lem:reflectioncount}
\[
  \sum_{h/n\in I}\bigl(A(h)+A(q-h)-1\bigr)\e(-\theta_nh)
  = nS_n+\e(-\theta_nq)\!\!\sum_{v:\,(q-v)/n\in I}\!\!A(v)\e(\theta_nv)
   -\sum_{h/n\in I}\e(-\theta_nh).
\]
The last sum is $O(1/\norm{\theta_n})=o(n)$. The middle sum differs from
$nS'_n$ by at most $2\abs{2-q/n}n+2\le2d_in+2$ terms. Summing over $q$ and
using \eqref{eq:L1},
\begin{equation}\label{eq:BC}
  \frac{1}{\rho\abs{K_i}n}\sum_{q\in Q}\abs{B+C_0\e(-\theta_nq)}
  \le C_4(d_i+1/P)+2d_i+o(1).
\end{equation}
Suppose $(B,C_0)\ne(0,0)$. The continuous function
$g(y)=\abs{B+C_0\e(-y)}$ on $\TT$ has at most one zero. Let $\mathcal A$ be
an open arc of length $\eta/4$ containing it, if it exists, and let
$\gamma>0$ be the minimum of $g$ outside $\mathcal A$. The numbers $B$, $C_0$
and $\gamma$ do not depend on $i$ or $P$. The values $\theta_nq$ for rough
$q\in nK_i$ are equidistributed in $\TT$: the rough integers form $\varphi(W)$
progressions with difference $W$, and for each fixed $k\ne0$ the sum of
$\e(k\theta_nq)$ over such a progression is $O(1/\norm{kW\theta_n})=o(n)$.
Hence at most $(\eta/4+o(1))\rho\abs{K_i}n$ rough $q\in nK_i$ have
$\theta_nq\in\mathcal A$. Since $\abs{Q}\ge(\eta-o(1))\rho\abs{K_i}n$, the
left side of \eqref{eq:BC} is at least $\gamma(3\eta/4-o(1))$. Choosing $i$
large and then $P$ large contradicts \eqref{eq:BC}. Thus $B=C_0=0$ for every
convergent subsequence, which proves the claim for $I$. The same argument
applies to $-\theta_n$. Short intervals near $0$ and $2$ contribute at most
their length plus $o(1)$, which gives the claim for every fixed interval.
\end{proof}

For a step function $G$ on $[0,2]\times\Zhat$ let $G_n(v)=G(v/n,v)$ for
$1\le v\le2n$ and $G_n(v)=0$ otherwise. Put $A^0=\one_{[1,2n]}-A$.

\begin{lemma}\label{lem:uniform}
Let $G$ be a step function with values in $[0,1]$, supported in
$[0,2]\times\Zhat$. Then
\[
  \limsup_n\ \sup_{\theta\in\TT}\ \frac1n\Bigl|\sum_v\bigl(A(v)-G_n(v)\bigr)\e(\theta v)\Bigr|
  \ \le\ \norm{F-G}_{L^1(dx\,dr)}.
\]
The same bound holds with $A^0$ and $\one_{[0,2]}-G$ in place of $A$ and $G$.
\end{lemma}

\begin{proof}
Choose $\theta_n$ attaining the supremum up to $1/n$, and pass to a
subsequence realizing the $\limsup$. By a diagonal argument we may assume
that either $(\theta_n)$ is divergent or there is a fixed $k\ge1$ with
$n\norm{k\theta_n}$ bounded. In the first case both sums are $o(n)$, by
Lemma~\ref{lem:divergent} for $A$ and by summing geometric progressions for
$G_n$. In the second case, after passing to a further subsequence,
$\theta_n=a/k+c/n+o(1/n)$ modulo one for a fixed integer $a$ and a real $c$.
Then $\e(\theta_nv)=\e(av/k)\e(cv/n)+o(1)$ uniformly for $v\le2n$. The function
$(x,r)\mapsto\e(ar/k)\e(cx)$ is continuous on $[0,2]\times\Zhat$, so the two
normalized sums converge to $\int\e(ar/k+cx)F$ and $\int\e(ar/k+cx)G$, by weak
convergence and by \eqref{eq:cylinder}. Their difference has absolute value at
most $\norm{F-G}_1$. The statement for $A^0$ follows because
$A^0-(\one_{[0,2]}-G)_n=-(A-G_n)$.
\end{proof}

For a bounded function $H$ on $\RR\times\Zhat$ supported in $[0,2]\times\Zhat$
define
\[
  K_H(\lambda,t)=\int H(x,r)\,H(\lambda-x,t-r)\,dx\,dr,\qquad (\lambda,t)\in\RR\times\Zhat .
\]
By continuity of translation, $K_H$ is continuous. If $H$ and $G$ take values
in $[0,1]$, then $\abs{K_H-K_G}\le2\norm{H-G}_1$.

\begin{lemma}\label{lem:pairs}
For fixed $i$ and $P$,
\[
  \lim_n\frac{1}{\rho\abs{K_i}n^2}\sum_{q\in Q}\ \sum_{0<h<q}A(h)A(q-h)=\int K_F\,d\nu_{i,P},
\]
and the same holds with $A^0$ and $F^0$.
\end{lemma}

\begin{proof}
For finitely supported $a,b,c$ on $\ZZ$ write
$\hat a(\theta)=\sum_va(v)\e(\theta v)$. Then
$\sum_qc(q)\sum_ha(h)b(q-h)=\int_\TT\hat a\,\hat b\,\overline{\hat c}\,d\theta$.
Take $c=\one_Q$. Replacing $a=A$ by $G_n$ changes the sum by at most
$\sup\abs{\hat A-\hat G_n}\cdot\norm{\hat A}_2\norm{\hat{\one}_Q}_2
\le(\norm{F-G}_1+o(1))\,n\cdot\sqrt{2n}\cdot\sqrt{3n}$, by
Lemma~\ref{lem:uniform} and Parseval. The same holds for the second factor. For a
step function $G$, counting integers in intervals and residue classes gives
$n^{-1}\sum_hG_n(h)G_n(q-h)=K_G(q/n,q)+O_G(1/n)$ uniformly in $q\le3n$. Hence
the normalized sum for $G$ equals $\int K_G\,d\nu^n_{i,P}+o(1)$, which
converges to $\int K_G\,d\nu_{i,P}$ since $K_G$ is continuous. Letting
$G\to F$ in $L^1$ with $i$ and $P$ fixed proves the claim. The same argument
applies to $A^0$ and $F^0$.
\end{proof}

\begin{proposition}\label{prop:reflection}
The function $F$ takes only the values $0$ and $1$ almost everywhere, and for
every $b$ in the support of $\nu$,
\begin{equation}\label{eq:reflection}
  F(x,r)+F(2-x,b-r)=1\qquad\text{for almost every }(x,r)\in(0,2)\times\Zhat .
\end{equation}
\end{proposition}

\begin{proof}
For $q\in Q$, the sum $\sum_{0<h<q}\bigl(A(h)A(q-h)+A^0(h)A^0(q-h)\bigr)$
counts the integers $h\in(0,q)$ such that $h$ and $q-h$ are both in $V$ or are
both in $[1,2n]\setminus V$. For $d_in<h<q-d_in$ these are integers with
$N_q(h)\in\{0,2\}$, each contributing at most $\abs{N_q(h)-1}$. The other
values of $h$ number at most $2d_in+2$. By \eqref{eq:L1} and
Lemma~\ref{lem:pairs},
\[
  \int(K_F+K_{F^0})\,d\nu_{i,P}\le C_4(d_i+1/P)+2d_i .
\]
Letting $P\to\infty$ and then $i\to\infty$, and using the joint continuity of
$K_F$ and $K_{F^0}$, we obtain $\int(K_F+K_{F^0})(2,b)\,d\nu(b)=0$. The
integrand is continuous and nonnegative, so it vanishes on the support of
$\nu$. For such $b$, both $F(x,r)F(2-x,b-r)$ and
$(1-F(x,r))(1-F(2-x,b-r))$ vanish for almost every $(x,r)\in(0,2)\times\Zhat$.
Two numbers in $[0,1]$ with these two properties are $0$ and $1$ in some
order.
\end{proof}

\section{A finite modulus and monotone profiles}\label{sec:profiles}

\begin{lemma}\label{lem:modulus}
There is an integer $m\ge1$ such that $F(x,r)$ depends only on $x$ and on $r$
modulo $m$, for almost every $(x,r)$.
\end{lemma}

\begin{proof}
Every continuous character of $\Zhat$ has the form $\chi(r)=\e(ar/l)$ with
$\gcd(a,l)=1$, and $l$ is its order. Let
$f_\chi(x)=\int F(x,r)\overline{\chi(r)}\,dr$. If $l>1$, integrating
\eqref{eq:reflection} against $\overline{\chi(r)}$ and substituting $r'=b-r$
gives $f_\chi(x)+\overline{\chi(b)}f_{\bar\chi}(2-x)=0$ in $L^1(dx)$, for
every $b$ in the support of $\nu$. If $f_\chi\ne0$, then $\chi(b)$ takes the
same value for all $b$ in the support of $\nu$, so this support lies in a
single unit class modulo $l$. That class has $du$-measure $1/\varphi(l)$, and
$\nu\le du$ has mass at least $\eta$, so $\varphi(l)\le1/\eta$. Since
$\varphi(l)\ge\sqrt{l/2}$, only finitely many orders $l$ occur. Let $m$ be
their least common multiple. All Fourier coefficients of $F(x,\cdot)$ outside
the characters of order dividing $m$ vanish, which proves the lemma.
\end{proof}

For $r\in\ZZ/m\ZZ$ write $F_r(x)=F(x,r)$. Fix a class $b\in\ZZ/m\ZZ$ with
$\nu(b+m\Zhat)>0$. Then $b$ is a unit modulo $m$, and \eqref{eq:reflection}
reads $F_r(x)+F_{b-r}(2-x)=1$ for every $r$ and almost every $x\in(0,2)$.

\begin{lemma}\label{lem:edit}
For every step function $G$ with values in $[0,1]$,
\[
  \lim_n\frac1n\sum_{1\le v\le2n}\abs{A(v)-G_n(v)}=\norm{F-G}_1 .
\]
The same holds for $A^0$ and $F^0$.
\end{lemma}

\begin{proof}
For $a\in\{0,1\}$ and $g\in[0,1]$ we have $\abs{a-g}=a+g-2ag$. The averages of
$A$, $G_n$ and $AG_n$ converge to $\int F$, $\int G$ and $\int FG$ by
\eqref{eq:cylinder}. Since $F$ is $\{0,1\}$-valued,
$\int F+\int G-2\int FG=\norm{F-G}_1$.
\end{proof}

\begin{lemma}\label{lem:monotone}
For every $r\in\ZZ/m\ZZ$ there is $U_r\in[0,2]$ with
$F_r=\one_{(0,U_r)}$ almost everywhere on $(0,2)$. Moreover
\begin{equation}\label{eq:Usum}
  U_r+U_{b-r}=2\qquad\text{for every } r .
\end{equation}
\end{lemma}

\begin{proof}
The reflection identity at $2$ alone does not order the speeds. We obtain a
second identity at a point slightly below $2$. Let $J_i=(d_i,\inf K_i-d_i)$
and
\[
  K^{J_i}(\lambda,t)=\int_{J_i\times\Zhat}F^0(x,r)F^0(\lambda-x,t-r)\,dx\,dr,
\]
a continuous function. For $q\in Q$ and $h/n\in J_i$ we have $d_in<h<q-d_in$,
so $A^0(h)A^0(q-h)=1$ exactly when $N_q(h)=0$. By \eqref{eq:empty} the
normalized sum of $A^0(h)A^0(q-h)$ over $q\in Q$ and $h/n\in J_i$ is at most
$C_4/P+o(1)$. Replacing $A^0$ by a step approximation of $F^0$ costs at most
$2\norm{F^0-G}_1+o(1)$ per normalized inner sum, by Lemma~\ref{lem:edit}, and step
functions are counted as in Lemma~\ref{lem:pairs}. Hence
$\int K^{J_i}d\nu_{i,P}\le C_4/P$. Letting $P\to\infty$ gives
$\int K^{J_i}d\nu_i=0$, so $K^{J_i}$ vanishes on the support of $\nu_i$.

Since $\nu_i\to\delta_2\otimes\nu$ and the cylinder $\RR\times(b+m\Zhat)$ is
open and closed, $\nu_i$ gives it positive mass for all large $i$ in our
subsequence. Choose $(\lambda_i,t_i)$ in the support of $\nu_i$ with
$t_i\equiv b\pmod m$, so $\lambda_i\in\overline{K_i}$. Since $F$ depends only
on $r$ modulo $m$, for every $r$ and almost every $x\in J_i$ we get
$(1-F_r(x))(1-F_{b-r}(\lambda_i-x))=0$, that is,
$F_r(x)+F_{b-r}(\lambda_i-x)\ge1$. Combined with
$F_r(x)=1-F_{b-r}(2-x)$ this gives $F_{b-r}(\lambda_i-x)\ge F_{b-r}(2-x)$.
Put $s_i=2-\lambda_i\in[\tau_i/16,3\tau_i]$ and $y=2-x$. Replacing $b-r$ by $r$,
we obtain $F_r(y-s_i)\ge F_r(y)$ for almost every
$y\in(2d_i,\,2-d_i)$.

Let $\phi\ge0$ be smooth with compact support in $(0,2)$. For large $i$,
integrating the last inequality against $\phi$ gives
$\int F_r(y)\bigl(\phi(y+s_i)-\phi(y)\bigr)/s_i\,dy\ge0$, and letting
$i\to\infty$ gives $\int F_r\phi'\ge0$. Thus the distributional derivative of
$F_r$ on $(0,2)$ is nonpositive, so $F_r$ agrees almost everywhere with a
nonincreasing function. A nonincreasing function with values in $\{0,1\}$
almost everywhere is $\one_{(0,U_r)}$ almost everywhere. Finally
\eqref{eq:reflection} gives
$\one_{(0,U_r)}(x)+\one_{(2-U_{b-r},2)}(x)=1$ for almost every $x$, which is
\eqref{eq:Usum}.
\end{proof}

Let $M_n$ be the set of integers $1\le v\le2n$ with $v/n<U_{v\bmod m}$. By
Lemma~\ref{lem:edit} with $G=F$, which is a step function, $\abs{V\triangle M_n}=o(n)$.
By Lemma~\ref{lem:rows}, $D_n(V)\ge D_n(M_n)-2\abs{V\setminus M_n}/n$. Hence
\begin{equation}\label{eq:modelzero}
  D_n(M_n)\to0
\end{equation}
along our subsequence. In the next section we use \eqref{eq:modelzero} in the
following form. If for some fixed parameters there are at least $cn^2$ grid
points as in Lemma~\ref{lem:centres} for the sets $M_n$, for infinitely many $n$ in
the subsequence, then we have a contradiction.

\section{Classification of the profiles}\label{sec:classification}

The grid points used in this section come from the following count.

\begin{lemma}\label{lem:rectangle}
Let $R$ be a fixed open rectangle in $\{(y,z)\in\RR^2:0<z<y\}$ with $y$ bounded,
let $b$ be a unit modulo $m$ and $c$ any class modulo $m$. Then for large $n$
there are at least $c_Rn^2$ pairs of coprime integers $(q,h)$ with
$(q/n,h/n)\in R$, $q\equiv b$ and $h\equiv c\pmod m$, where $c_R>0$ depends on
$R$, $m$ and $b$, $c$ only.
\end{lemma}

\begin{proof}
No prime dividing $m$ divides $q$. For a fixed $L$, the Chinese remainder
theorem shows that the pairs with no common prime factor up to $L$ have
density $\operatorname{area}(R)\,m^{-2}\prod_{p\le L,\,p\nmid m}(1-p^{-2})$ in
the scaled rectangle, which is bounded below uniformly in $L$. Pairs with a
common prime factor $p>L$ number at most
$\sum_{L<p\le Cn}(Cn/p+1)^2\le C'n^2/L+O(n\log n)$.
\end{proof}

For each such pair we use the reduced point $\ell/q$ with
$\ell h\equiv\pm1\pmod q$, and distinct pairs give distinct reduced points.
In each argument below, all inequalities hold with a fixed margin on a small
open rectangle, so Lemma~\ref{lem:centres} applies to $M_n$ and contradicts
\eqref{eq:modelzero}. Recall that every element of $M_n$ is at most $2n$, and
that an element $v$ of residue class $r$ belongs to $M_n$ exactly when
$v/n<U_r$, up to $O(m)$ integers at the endpoints. We write $X=v/n$ for the
normalized size of a speed.

\begin{lemma}\label{lem:U0}
$U_0\ge1$, and hence $U_b\le1$. In $M_n$, every $q\equiv b\pmod m$ with
$q>n$ is free.
\end{lemma}

\begin{proof}
Suppose $U_0<1$ and take $q\equiv0\pmod m$ with $q/n$ in a fixed compact
interval inside $(U_0,1)$. Every multiple of $q$ is in class $0$ and exceeds
$U_0n$, so no element of $M_n$ is divisible by $q$. At every reduced point
$\ell/q$ every element of $M_n$ is at distance at least $1/q$ from $\ZZ$,
which exceeds $1/n$ by a fixed factor. By Lemmas~\ref{lem:numerators} and~\ref{lem:centres}
this contradicts \eqref{eq:modelzero}. Thus $U_0\ge1$, and $U_b=2-U_0\le1$ by
\eqref{eq:Usum}. If $q\equiv b$ and $q>n$, then $q/n>U_b$ and $2q>2n$.
\end{proof}

\begin{lemma}\label{lem:threevalues}
Every $U_r$ belongs to $\{0,1,2\}$, and $U_r=0$ if and only if $U_{r+b}=2$.
\end{lemma}

\begin{proof}
We first show that $F_r(x)+F_{r+b}(x+1)\ge1$ for every $r$ and almost every
$x\in(0,1)$. Otherwise there are $r$ and $x\in(0,1)$ with $x>U_r$ and
$x+1>U_{r+b}$. Take $q\equiv b$ and $h\equiv r\pmod m$ with $h/n$ close to $x$
and $q/n$ slightly larger than $1$, choose $\ell$ with $\ell h\equiv-1\pmod q$,
and shift by $u/(nq)$ with $u=1/10$. The speeds with residue $-1$ are
congruent to $h$, namely $h$ and $h+q$ (since $h+2q>2n$). They are absent,
because $h/n>U_r$ and $(h+q)/n>x+1>U_{r+b}$ up to the size of the
rectangle. No speed has residue $0$, by Lemma~\ref{lem:U0}. A speed with residue
$+1$ is congruent to $-h$, so it is at least $q-h$ and $X\ge1-x-o(1)$, which is
bounded away from $0$. After the shift its distance from $q\ZZ$ is
$1+uX>q/n$, provided $q/n$ is close enough to $1$. Speeds with residue of
absolute value at least $2$ remain at distance at least $2-2u>q/n$. This
contradicts \eqref{eq:modelzero}.

Averaging over $r$ and integrating over $x\in(0,1)$,
\[
  \frac1m\sum_{r}\int_0^1\bigl(F_r(x)+F_{r+b}(x+1)\bigr)\,dx=\int F\,dx\,dr=1,
\]
since $r+b$ runs over all classes as $r$ does. As the integrand is at least
$1$ almost everywhere, $F_r(x)+F_{r+b}(x+1)=1$ for almost every $x\in(0,1)$.
Both terms are nonincreasing in $x$, so both are constant almost everywhere on
$(0,1)$. Hence each $U_r$ lies in $\{0\}\cup[1,2]$ and in $[0,1]\cup\{2\}$,
and so in $\{0,1,2\}$. Moreover $U_r=0$ exactly when $F_r=0$ on $(0,1)$, which
happens exactly when $F_{r+b}=1$ on $(1,2)$, that is, $U_{r+b}=2$.
\end{proof}

Index the classes by $i\in\ZZ/m\ZZ$ through $i\mapsto ib$, which is a
bijection since $b$ is a unit. Let $Z=\{i:U_{ib}=0\}$. By
Lemma~\ref{lem:threevalues}, the set of $i$ with $U_{ib}=2$ is $Z+1$. By
\eqref{eq:Usum}, it is also $1-Z$. Hence $Z=-Z$. Moreover $0\notin Z$ by
Lemma~\ref{lem:U0}, and $Z$ contains no two consecutive indices, since an index in
both $Z$ and $Z+1$ would have $U$ equal to $0$ and to $2$.

\begin{lemma}\label{lem:doubling}
Let $T=Z-1$. If $p\in T$, then $2p\in T$ and $2p+2\in T$.
\end{lemma}

\begin{proof}
Let $\delta>0$ be small and fixed. Take $q\equiv b$ and $h\equiv-pb\pmod m$
with $q/n$ close to $1+\delta$ and $h/n$ close to $3\delta/2$, choose $\ell$
with $\ell h\equiv1\pmod q$, and shift by $u/(nq)$ with $u=3/4$. We check
every residue, writing $\lambda=1+\delta$ for the threshold.
\begin{itemize}
\item Residue $0$: the speeds $jq$ are in class $jb$. For $j=1$ we have
  $X\approx\lambda>1\ge U_b$, and for $j\ge2$ we have $X>2$. None is present.
\item Residue $+1$: the speeds are $h+jq$ with $j\ge0$, so
  $X\ge3\delta/2-o(1)$ and the distance $1+uX\ge1+9\delta/8-o(1)$ exceeds
  $\lambda$.
\item Residue $-1$: the speeds are $jq-h$ with $j\ge1$, in class $(j+p)b$. For
  $j=1$ the index $p+1$ lies in $Z$, so the speed is absent. For $j\ge2$ we
  have $X\ge2+\delta/2-o(1)>2$.
\item Residue $+2$: the distance $2+uX$ exceeds $\lambda$. Residues of
  absolute value at least $3$: the distance is at least $3-2u=3/2>\lambda$.
\item Residue $-2$: the speeds are $jq-2h$ with $j\ge1$, in class $(j+2p)b$,
  with $X\approx j\lambda-3\delta$. For $j=1$ the distance
  $2-uX\approx5/4+3\delta/2$ exceeds $\lambda$. For $j\ge3$ we have $X>2$. For
  $j=2$ we have $X\approx2-\delta\in(1,2)$ and the distance is about
  $1/2+3\delta/4<\lambda$, so this speed blocks the grid point exactly when it
  is present, that is, when $U_{(2p+2)b}=2$.
\end{itemize}
If $U_{(2p+2)b}\ne2$, all speeds clear the threshold with a fixed margin on a
small rectangle, which contradicts \eqref{eq:modelzero}. Hence $2p+2\in Z+1$,
that is, $2p\in T$. Since $Z=-Z$, the set $T$ is invariant under
$p\mapsto-p-2$. Applying the first statement to $-p-2$ gives
$-2p-4\in T$, and hence $2p+2\in T$.
\end{proof}

\begin{proposition}\label{prop:classification}
Either $U_r=1$ for every $r$, or $m$ is even, $U_r=2$ for every even $r$, and
$U_r=0$ for every odd $r$. Consequently
$\dist(V,P_1(n))=o(n)$ or $\dist(V,P_2(n))=o(n)$ along the subsequence.
\end{proposition}

\begin{proof}
If $Z$ is empty, then $U_r=1$ for all $r$ by Lemma~\ref{lem:threevalues}, and $M_n$
is $\{1,\dots,n-1\}$ up to $O(m)$ elements. Otherwise $T$ is nonempty and, by
Lemma~\ref{lem:doubling} and induction, contains $2^lp+2j$ for all $0\le j<2^l$,
whenever $p\in T$. Taking $2^l\ge m$ shows that $T$ contains a coset of
$2(\ZZ/m\ZZ)$. If $m$ is odd, this coset is all of $\ZZ/m\ZZ$, so $Z$ is
everything and contains $0$, which is impossible. If $m$ is even, then
$2^lp$ is even, so $T$ contains every even index. Since $T=Z-1$ contains no
two consecutive indices, $T$ is exactly the set of even indices. Then $Z$ is
the set of odd indices and $Z+1$ the set of even indices. As $b$ is odd, the
index $i$ and the class $ib$ have the same parity. Hence $U_r=2$ for even $r$
and $U_r=0$ for odd $r$, and $M_n$ is $\{2,4,\dots,2n-2\}$ up to $O(m)$
elements. In both cases $\abs{V\triangle M_n}=o(n)$ gives the conclusion.
\end{proof}

\begin{proof}[Proof of Theorem~\ref{thm:stability}]
Suppose the conclusion fails. Then there are $\beta>0$ and an infinite set of
indices along which both distances are at least $\beta n_j$. Replace the
$o(n_j)$ elements of $V_j$ above $2n_j$ by unused integers in $[1,2n_j]$. By
Lemma~\ref{lem:rows} the strict measure still tends to $0$, and both distances
remain at least $\beta n_j-o(n_j)$. Applying
Sections~\ref{sec:free}--\ref{sec:classification} to
these sets yields a further subsequence along which one of the distances is
$o(n_j)$, which is a contradiction.
\end{proof}

\section{Replacement near the two templates}\label{sec:replacement}

In this section we prove Theorem~\ref{thm:replacement}. Fix $g\in\{1,2\}$ and let
$V$ have $n-1$ elements, $\max V\le7n/3$ and $r=\dist(V,P_g(n))$. Suppose
$V$ has no lonely time. All constants $C,c$ below are absolute.

\paragraph{Template units and matching.}
An element $v\in V$ divisible by $g$ is called \emph{integral}, and we write
$w=v/g$ for its value in template units. If $g=2$, the remaining elements of
$V$ are odd. A \emph{hole} is an integer $d\in[1,n-1]$ with $gd\notin V$, and
an \emph{extra} is an element of $V\setminus P_g(n)$. There are exactly $r$
holes and $r$ extras. Offer an integral extra with $w\in(n,2n)$ to the hole
$w/2$ if $w/2$ is an integer hole, and offer an integral extra with
$w\in(2n,7n/3]$ to the hole $w/3$ if $w/3$ is an integer hole. Each extra is
offered at most once. For each hole that receives at least one offer, assign
one of them to it. Let $S$ be the set of holes without an assigned extra and
$E$ the set of extras not assigned to a hole. Then $\abs{S}=\abs{E}=:s\le r$.

If $s=0$, every extra is integral and equals $2d$ or $3d$ for a hole $d$, and
lies in $(n,2n)$ or $(2n,7n/3]$. No element of $V$ is then $g$ times a multiple
of $n$, so $t=1/(gn)$ satisfies $\norm{vt}=\norm{w/n}\ge1/n$ for every
$v\in V$, a contradiction. Hence $s\ge1$.

\paragraph{Holes close to $n$.}
Let $d\in S$ with $d>4n/5$. The integral multiples of $d$ up to $7n/3$ are $d$,
which is a hole, $2d\in(n,2n)$, which would have been offered to $d$, and
nothing else, since $3d>7n/3$. If $g=1$, the time $1/d$ is therefore lonely,
a contradiction. If $g=2$, consider the times $a/(2d)$ with $a$ a unit modulo
$2d$. An integral element $2w$ satisfies $\norm{wa/d}\ge1/d>1/n$, since
$d\nmid w$. An odd element $v$ has $av$ odd, and $\norm{av/(2d)}<1/n$ forces
$av\equiv\pm1\pmod{2d}$, since $2d<2n$. For each odd $v$ this holds for at
most two units $a$. The odd elements are extras in $E$, so a lonely time
exists unless $\varphi(d)\le\varphi(2d)\le2s$. In that case
$f(d)\ge d/(2s)>2n/(5s)$, and by Lemma~\ref{lem:moment} there are at most
$Cs^2/n$ such holes.

\paragraph{A family of grids for each hole.}
For a hole $d$ with deficit $D=n-d\ge n/100$ consider integers $x$ with
\begin{equation}\label{eq:xchoice}
  n+D/20<x<n+D/10,\qquad \gcd(x,6d)=1,\qquad x\equiv-d\pmod4\ \text{if $d$ is odd}.
\end{equation}
To obtain a lower bound, choose one odd class modulo $12$ prime to $3$
and, when $d$ is odd, congruent to $-d$ modulo $4$. Such a class always
exists. Within it we impose coprimality to the prime divisors of $d$
other than $2$ and $3$. By
inclusion and exclusion the number of such $x$ is at least
$D/(240f(d))-2^{\omega(d)+1}$, where $\omega(d)$ is the number of prime
factors of $d$. Since $f(d)$ and $2^{\omega(d)}$ are $O(n^{1/4})$, this is at
least $cn/f(d)$ for large $n$.

For such an $x$ put $q=2x+d$. Writing $x=n+z$, we have $q=3n-D+2z$, so
$2n<q<3n$. Since $\gcd(x,q)=\gcd(x,d)=1$ and $x$ is odd, there is $a$ with
$ax\equiv1\pmod{gq}$. Consider $t=a/(gq)$. For an integral element $v=gw$ we
have $vt\equiv wa/q$, and $\norm{wa/q}<1/n$ forces
$wa\equiv0,\pm1,\pm2\pmod q$, since $q/n<3$. Equivalently
$w\equiv0,\pm x,\pm2x\pmod q$, and $2x\equiv-d\pmod q$. Every positive
integer at most $7n/3$ in these classes belongs to the list
\begin{equation}\label{eq:list}
  d,\quad x,\quad 2x,\quad x+d,\quad q,\quad q+d,
\end{equation}
since the next representatives $x+q$, $2q-x$, $2x+q$ and $2q$ all exceed $3n$.
\begin{itemize}
\item The integer $d$ is a hole, hence absent.
\item The integer $x$ lies in $(n,2n)$ and is odd, so it is not offered to any
  hole. If present it belongs to $E$.
\item The integer $2x$ lies in $(2n,3n)$ and is not divisible by $3$, so it is
  not offered. If present it belongs to $E$.
\item The integer $x+d=2n-D+z$ lies in $(n,2n)$. If it is assigned, its hole
  is $h_1=(x+d)/2$, which requires $d$ odd. Then $x+d\equiv0\pmod4$, so $h_1$
  is even, and $n-h_1=(D-z)/2\in(9D/20,D/2)$, so $h_1>n/2$.
\item If $q$ or $q+d$ is assigned, its hole $h_2=q/3$ or $(q+d)/3$ satisfies
  $2n/3<h_2\le7n/9$.
\end{itemize}
Template elements are $g$ times integers in $[1,n-1]$, and $d$ is the only
integer of \eqref{eq:list} in that range, so template elements never block.
If $d>n/2$, then $q>2n+n/2>7n/3$, so only the child $h_1$ can occur, and only
for odd $d$.

If $g=2$, an odd element $v$ blocks $t$ only if $\abs{e}<2q/n<6$, where $e$ is
the representative of $av$ modulo $2q$ in $(-q,q]$. Since $av$ is odd,
$e\in\{\pm1,\pm3,\pm5\}$, and $v\equiv ex\pmod{2q}$, so
\[
  v=ex+2jq=(4j+e)x+2jd
\]
for an integer $j$ with $\abs{j}\le1$, because $v\le7n/3$, $x<1.1n$ and
$q>2n$. The coefficient $4j+e$ is odd, hence nonzero. For fixed $v$ and $d$
this determines $x$ for each of the at most $18$ choices of $(j,e)$. Likewise
an integral element in \eqref{eq:list} other than $d$ is a linear form in $x$
with nonzero coefficient, so for fixed $w$ and $d$ it occurs for at most $5$
values of $x$. Thus every element of $V$ blocks at most $18$ of the grids
attached to a fixed hole $d$.

\paragraph{Counting.}
Let $H_0$ be the set of $d\in S$ with $d\le4n/5$, and let $H_{i+1}$ be the set
of holes whose assigned extras occur in \eqref{eq:list} for some $d\in H_i$
and some $x$ satisfying \eqref{eq:xchoice}. By the observations above, every
element of $H_1$ exceeds $n/2$. An even hole above $n/2$ has no children, and
an odd one has only even children. Hence $H_3=\emptyset$. Holes in $H_0$ have
$D\ge n/5$. The child $h_1$ has deficit greater than $9D/20$, and $h_2$ has
deficit at least $2n/9$. Hence every hole in $H_0\cup H_1\cup H_2$ has
deficit at least $n/100$.

Since $V$ has no lonely time, each grid attached to $d\in H_i$ is blocked by
an element of $E$ or by an assigned extra whose hole lies in $H_{i+1}$. Each
such element blocks at most $18$ grids, so
\[
  \frac{cn}{f(d)}\le18\bigl(s+\abs{H_{i+1}}\bigr)\qquad\text{for every } d\in H_i .
\]
By Lemma~\ref{lem:moment}, $\abs{H_i}\le C(s+\abs{H_{i+1}})^2/n$. Starting from
$H_3=\emptyset$ and using $s\le n$, we obtain $\abs{H_2}\le Cs$, then
$\abs{H_1}\le Cs$, and then $\abs{H_0}\le Cs^2/n$. Adding the holes close to
$n$ gives $s=\abs{S}\le Cs^2/n$. Since $s\ge1$, this forces $s\ge n/C$. If
$\alpha<1/C$, this contradicts $s\le r\le\alpha n$, which proves
Theorem~\ref{thm:replacement}.

\begin{remark}
The estimates in this proof give an algorithm for computing $\alpha$ and
$N$. We do not optimize or evaluate these constants here.
\end{remark}

\section{Proof of the main theorem}\label{sec:main}

\begin{proof}[Proof of Theorem~\ref{thm:main}]
Suppose the theorem is false. Then for every integer $j\ge3$ there is a set
$V_j$ of $n_j-1$ distinct positive integers with no lonely time, with
$\max V_j\le(2+1/j)n_j$, and with $n_j\ge j$ increasing. Since $V_j$ has no
lonely time, $D_{n_j}(V_j)=0$. At most $n_j/j$ elements of $V_j$ exceed $2n_j$,
by distinctness. By Theorem~\ref{thm:stability} there is a subsequence and a fixed
$g\in\{1,2\}$ with $\dist(V_j,P_g(n_j))=o(n_j)$. Since $2+1/j\le7/3$,
Theorem~\ref{thm:replacement} gives a lonely time for all large $j$ in this
subsequence, a contradiction.

For the rational form, the set of lonely times in $[0,1]$ is the intersection
over $v\in V$ of the sets $\{t:\norm{vt}\ge1/n\}$, each of which is a finite
union of closed intervals with rational endpoints of the form $(i\pm1/n)/v$,
together with $0$ and $1$. A nonempty finite intersection of such sets
contains one of these rational endpoints.
\end{proof}

\section{Remarks}\label{sec:remarks}

\paragraph{Effectivity.}
The proof of Theorem~\ref{thm:stability} passes to weak limits three times, in the
physical size $n$, in the sieve parameter $P$ and in the band index $i$, and
it does not give a rate. An explicit $\epsilon$ in Theorem~\ref{thm:main} would
follow from an explicit pair $(\kappa,N)$ such that every set $V\subset[1,2n]$
of $n-1$ integers at distance at least $\alpha n/2$ from both templates has
$D_n(V)\ge\kappa$ for $n\ge N$. Indeed one may then take
$\epsilon=\min(1/3,\alpha/4,\kappa/4)$ and $n_0=\max(N,N_{\mathrm{rep}})$,
where $\alpha$ and $N_{\mathrm{rep}}$ are the constants of
Theorem~\ref{thm:replacement}.

\paragraph{Formal verification.}
Theorems~\ref{thm:main}, \ref{thm:stability} and~\ref{thm:replacement} have
been formalized in the Lean~4 proof assistant with the Mathlib library. The
source code and instructions for checking it are in the
\href{https://github.com/bogdan27182/lr-2n}{GitHub repository}. The formal
proofs use only the standard axioms of Lean, namely propositional
extensionality, the axiom of choice and the soundness of quotients. Outside
Sections~\ref{sec:limits}--\ref{sec:profiles} the formalization follows the
arguments given here, and Lemma~\ref{lem:reflectioncount} is used in a finitary
form. In place of the limit objects and the arguments of
Sections~\ref{sec:fourier} and~\ref{sec:profiles}, it proceeds as follows.
\begin{itemize}
\item Lemmas~\ref{lem:divergent}--\ref{lem:pairs} are proved as explicit
  inequalities that hold for all large $n$ and all $V\subset[1,2n]$ with small
  $D_n(V)$, without passing to a subsequence.
\item The modulus of Lemma~\ref{lem:modulus} is replaced by the least common
  multiple $M$ of the integers $l$ with $\varphi(l)\le1/\eta$, which is fixed
  in advance. Near a rational $a/l$ with $\varphi(l)>1/\eta$ the argument of
  Lemma~\ref{lem:divergent} still applies, because the denominators for which
  it fails lie in a single residue class modulo $l$, and such a class contains
  too few of the free denominators.
\item The step functions in Lemma~\ref{lem:uniform} are replaced by averages
  of $A$ over short progressions with difference $M$. Their exponential sums
  are those of $A$ multiplied by an explicit kernel.
\item Instead of the profile $F$, the formalization uses the limit $C_r(x)$ of
  $M/n$ times the number of speeds $v\le xn$ with $v\equiv r\pmod M$. The
  inequalities given by free denominators that approach $2n$ from below show
  that each $C_r$ is concave. The pair counts rule out an interval on which
  the slopes of $C_r$ stay away from $0$ and $1$. Hence
  $C_r(x)=\min(x,U_r)$ for $x\ge0$, with $U_r+U_{b-r}=2$.
\end{itemize}

\paragraph{Larger speeds.}
The method suggests the following problem. For a fixed $C>2$, is it true that
every set of $n-1$ distinct positive integers with $\max V\le Cn$ has a lonely
time when $n$ is large? The analogue of Theorem~\ref{thm:stability} at height $C$
would require a classification of the limit profiles with vanishing strict
measure at that height, and the examples of Zhang~\cite{Zhang2026} show that
sets with no strictly lonely time can have elements of order $n\log n$.

\paragraph{Origin of the proof and use of AI.}
Our original idea was to find lonely times by embedding the runners in a larger
race in which all runners become equally spaced at a rational time. We guided
the search that followed. AI systems developed the proof for bounded speeds,
reviewed the arguments, and wrote the Lean formalization. We have checked the
proof and take full responsibility for the final manuscript.

\authoraddresses
\end{document}